\documentclass{article}
\usepackage[utf8]{inputenc}
\usepackage[english]{babel}
\usepackage{csquotes}
\usepackage{biblatex}
\usepackage{hyperref}

\usepackage{dirtytalk}

\usepackage{ dsfont }
\usepackage{amssymb}
\usepackage{amsmath}        
\usepackage{amsfonts}       
\usepackage{amsthm}         
\usepackage{bbding}         
\usepackage{bm}             
\usepackage{graphicx}       
\usepackage{fancyvrb}       
\usepackage{indentfirst}    
\usepackage{icomma}         
\usepackage{dcolumn}        
\usepackage{booktabs}       
\usepackage{paralist}       
\usepackage{xcolor}         
\usepackage{ dsfont }
\usepackage{enumitem}

\input xy                         
\xyoption{all}
\usepackage{amsmath,amscd}
\usepackage{textcomp}
\theoremstyle{plain}
\newtheorem{veta}{Věta}
\newtheorem{Thm}[veta]{Theorem}
\newtheorem{Prop}[veta]{Proposition}
\newtheorem{Ex}[veta]{Example}

\newtheorem{Lemma}[veta]{Lemma}

\theoremstyle{plain}
\newtheorem{Def}[veta]{Definition}
\newtheorem{Remark}{Remark}

\theoremstyle{remark}

\theoremstyle{plain}

\usepackage[pagewise]{lineno}

\newcommand{\Z}{\mathbb{Z}}
\newcommand{\N}{\mathbb{N}}

\DeclareMathOperator{\End}{End}
\DeclareMathOperator{\Hom}{Hom}
\DeclareMathOperator{\soc}{soc}

\DeclareMathOperator{\toph}{top}

\newenvironment{dukaz}{
  \par\medskip \noindent
  \textit{Proof}.
}{

\rightline{$\qedsymbol$}
}

\usepackage{blindtext}
\title{When are linearly compact rings pseudo-Frobenius?}
\author{Dominik Krasula
}

\begin{document}
 \maketitle 
\begin{abstract}
We show that several classical characterisations of quasi-Frobenius rings extend to semiperfect rings with Nakayama permutations (Theorem. 6). Combined with Xue's description of pseudo-Frobenius (PF) rings as linearly compact rings with Nakayama permutations and essential socles, this yields characterisations of PF rings among linearly compact rings. In particular, we get a new proof that PF rings are precisely linearly compact dual rings. Furthermore, we prove that a ring $R$ is PF if and only if the lattices of left and right submodules of $R^n$ are anti-isomorphic for some $n\geq 2$. We also show that, unlike linear compactness, being PF is not determined by the Peirce decomposition of the ring.

\end{abstract}
\textbf{Keywords:}  Pseudo-Frobenius rings, Linearly compact rings, Nakayama permutation, Dual rings

\medskip 

\noindent \textbf{Mathematics Subject Classification:} 

Primary: 16L60, 16D50

Secondary: 16L30, 16D90, 16D25

\medskip 

\noindent \textbf{Author:} RNDr. Dominik Krasula

Charles University, Faculty of Mathematics and Physics, 

Department of Algebra

Sokolovská 49/83, 186 75 Praha 8, Czech Republic

krasula@karlin.mff.cuni.cz

ORCID: 0000-0002-1021-7364

\medskip  

\noindent  This research was part of the GA UK, project number 310226. It was supported by  GA ČR 26-22734S and  UNCE/24/SCI/022 and SVV-2025-260837.

\medskip  

\noindent \textbf{Declarations of interest}: I have nothing to declare.

\medskip 

\noindent \textbf{AI Declaration} Claude Opus 5.5 was used for proofreading of the draft of the manuscript. Furthermore, Opus 5.5

\begin{itemize}
    \item Wrote a simpler version of my original argument in the final paragraph of the proof of Proposition \ref{PropKasch}.

\item Suggested the ring used in Example \ref{ExLcnotess}.

\item Wrote down Example \ref{ExPFstruct} after being provided with a description of the two rings I want to use in that example.

\item Suggested an argument that the Condition \ref{CAnnsinglen} implies Condition \ref{CPF} even without assuming that the ring is linearly compact. 
\end{itemize}

\section{Introduction}

A ring is \textit{pseudo-Frobenius (PF)} if the \textit{standard duality} $(-)^*:=\Hom_R(-, R)$ is a Morita duality. It is said to be a \textit{quasi-Frobenius (QF) ring} if it is further Artinian.

The study of QF rings predates the notion of Morita duality and originally focused on lattice duality. T. Nakayama laid the foundations for quasi-Frobenius and Frobenius algebras in [Nak. 39], showing that a finite-dimensional unital algebra over a field is QF if and only if it possesses what we now call a \textit{Nakayama permutation} (Def. \ref{DefNak}) and is called Frobenius if the Nakayama permutation preserves multiplicities. Furthermore, an algebra is QF if and only if it is what is now called a \textit{dual ring}, i.e., annihilator maps induce a duality between left and right ideals. A QF algebra is Frobenius if, furthermore, the annihilator maps behave well with respect to the dimensions of ideals [Nak. 39, Thms. 1, 2]. 

Motivated by the observation that \say{\textit{most of those results ($\dots$), which are concerned with Frobeniusean and quasi-Frobeniusean algebras, can be extended to [Artinian rings]}}, Nakayama defined QF rings and Frobenius rings  in [Nak. 41a] by means of the Nakayama permutation, noting that \say{\textit{this definition does not have much significance for itself [in the Artinian case], contrary to the case
of algebras}}, and that this work \say{\textit{may be considered as a study of the structure of [Artinian dual rings]}}.

K. Fuller demonstrated the importance of the Nakayama permutation in [Ful. 69]. He proved that given a primitive idempotent $e$ in an Artinian ring $R$, the right module $eR$ is injective if and only if there exists a primitive idempotent $f\in R$ such that they form an \textit{i-pair} $(eR, Rf)$, that is, if and only if $\soc(eR)\cong \toph(fR)$ and $\soc(Rf)\cong \toph(Re)$. In this case, the bimodule $eRf$ defines a Morita duality [Ful. 69, Thm. 3.1]. Hence, a Nakayama permutation in an Artinian ring, if it exists, is a permutation of a basic set of primitive idempotents such that each pair of subsequent idempotents forms an i-pair.

Similarly to Nakayama's observation that various results about QF algebras hold in QF rings, many properties of the Nakayama permutation are not restricted to Artinian rings. W. Xue generalised Fuller's theorem to semiperfect rings with essential socles [Xue 97, Thm. 7], discussing the relation between linearly compact and injective primitive ideals. As a consequence, a ring is PF if and only if it is linearly compact rings with essential socles and Nakayama permutation [Xue 97, Cor. 9].

\subsection{Main results}

 We believe that the Nakayama permutation is a key invariant to use in the study of QF rings, their generalisations and lattice dualities.  
Throughout the article, we show how the Nakayama permutation determines the structure of a ring and how classical results generalise to the semiperfect setting.

 Xue's characterisation of PF rings (Prop. \ref{PropXue}) allows us to apply our general results on Nakayama permutation, originally gathered in a conference paper  [Kra. 26b],  to provide various characterisations of when linearly compact rings are PF. 

Our main result is split in two parts which, informally, are as follows:

Theorem \ref{ThmMain}: For a semiperfect ring, having a Nakayama permutation and coinciding socles is equivalent to being Kasch and minannihilator, and to the annihilator maps giving dualities between the top and the socles. Under essential socles it is also equivalent to the lattice conditions, mininjectivity and Kasch QF-2.

Theorem \ref{ThmPF} A linearly compact ring $R$ is a PF ring if and only if ${}_R\mathcal L(R)\cong_{op}\mathcal L_R(R)$ are  anti-isomorphic. Futhermore, any ring satisfying ${}_R\mathcal L(R^n)\cong_{op}\mathcal L_R(R^n)$ for some integer $n>1$ is PF (Thm. \ref{ThmLinear}).

This shows that the double-annihilator property of codes characterises PF rings among linearly compact rings.  
 In our previous work, we utilised the Nakayama permutation to show that a finite  ring $R$ is Frobenius if and only if for any left module (code) $C\leq R^n$, it holds that $|C||C^\perp|=|R^n|$, where $C^\perp$ is the right annihilator of $C$ [Kra. 26c, Thm. 15]. So far, this result was only known for commutative rings and was proved using MacWilliams identities [Dou. 26].

Linear compactness is a natural assumption in the study of PF rings since
every ring with a Morita duality is linearly compact. Moreover, it is what
we call a \textit{structural property}: a semiperfect ring can be viewed as
assembled from local rings and bimodules over them, and whether the ring is
linearly compact depends only on these building blocks, not on how they are
multiplied together (Thm. \ref{ThmStruct}, cf. [KT 17]). Being PF is more
subtle: two rings built from the same blocks may differ in whether they are
PF (Ex. \ref{ExPFstruct}).

\medskip

The paper is organised as follows. Section \ref{SecSem} recalls semiperfect
rings and fixes the notation for their idempotents.  Section \ref{SecAnn} introduces annihilators and
closed ideals, and Section \ref{SecQF} surveys the classical characterisations
of QF rings that motivate our results.

In Section \ref{SecNak}, we define the Nakayama permutation of a semiperfect
ring and prove Theorem \ref{ThmMain}, which characterises when a semiperfect ring has a Nakayama permutation and coinciding socles.

Section \ref{SecPF}
gathers the basic facts on linear compactness and Morita duality and shows
that both are structural properties (Thm. \ref{ThmStruct}), whereas being PF
is not (Ex. \ref{ExPFstruct}) and characterise when are linearly compact rings PF (Thm. \ref{ThmPF}).
 
\section{Preliminaries}

Properties of semiperfect rings needed in the sequel are gathered in Section \ref{SecSem}.  Section \ref{SecAnn} then discusses annihilator maps and closed ideals. As the main results of this paper are generalisations of properties of QF rings, we gather historical notes QF rings in Section \ref{SecQF}.

Given a fixed ring $R$, we denote its left and right socles by $S_l$ and $S_r$, respectively, and its Jacobson radical by $J$. When we say that $R$ \textit{has essential socles}, we mean that $S_l$ is essential as a left ideal and $S_r$ is essential as a right ideal.   

When referring to a side-specific condition (such as Artinian, injective, etc.) of a ring or a bimodule without specifying a side, we always mean that the condition holds on both sides. 

\subsection{Semiperfect rings and simple modules}\label{SecSem}

As in the case of finite rings, the unity of a semiperfect ring can be written as a sum of finitely many pairwise orthogonal local idempotents.  This property characterises semiperfect rings, and in such rings, an idempotent is local if and only if it is primitive [Mül 70, Thm. 1]. 

When working with a semiperfect ring $R$, we fix the following notation: The ring $R$ has a complete set of pairwise orthogonal primitive idempotents $e_1, \dots, e_m$, and we assume they are ordered in such a way that for some $k\leq m$, the  left (right) ideals $Re_1, \dots, Re_k$ ($e_1R, \dots, e_kR$)  form a complete set of representatives of the isomorphism classes of indecomposable finitely generated projective left (right) $R$-modules. Their simple tops $\toph(Re_i)$ and $\toph(e_iR)$ form a complete set of representatives of the isomorphism classes of simple left and right modules, respectively.

The idempotents $e_1,\dots, e_k$ form a \textit{basic set of idempotents}. Furthermore, there are positive integers $\mu_1,\dots, \mu_k$, called the \textit{multiplicities}, such that 
 \begin{gather*}
     R_R\cong (e_1R)^{\mu_1}\oplus \dots \oplus  (e_kR)^{\mu_k}  \\ 
          {}_R R\cong (Re_1)^{\mu_1}\oplus \dots \oplus  (Re_k)^{\mu_k},
 \end{gather*}
in the categories of right and left modules, respectively. 

The ring $\End_R(e_1R\oplus \dots \oplus e_kR)\cong eRe$, where $e=e_1+\dots + e_k$,  is called a \textit{basic ring of $R$}. Any ring $S$ Morita equivalent to $R$ is, up to isomorphism, determined by the choice of multiplicities. That is, there are positive integers $m_1, \dots, m_k$ such that $S\cong \End_R((e_1R)^{m_1}\oplus \dots \oplus (e_kR)^{m_k})$.

\subsection{Annihilators and closed ideals}\label{SecAnn}

Let $R$ be a ring and $M$ ($N$) be a left (right) $R$-module. Then the submodules of $M$ ($N$), ordered by inclusion, form a complete lattice, which we denote by ${}_R\mathcal{L}(M)$ ($\mathcal{L}_R(N)$).  We use $\cong_{op}$ to denote anti-isomorphism (also called a \textit{duality}) of lattices.

\begin{Def}
    Let $R$ be a ring and $X\subseteq R$.
    
    We define the \emph{left and right annihilators of $X$}  as \[{}^\perp X:=\{s\in R\mid sX=0 \}\quad \text{and} \quad X^\perp:=\{s\in R\mid Xs=0\}.\] 
\end{Def}

The left (right) annihilator of $X$ is a left (right) ideal of  $R$, and it coincides with the left (right) annihilator of the right (left) ideal of $R$ generated by $X$. Annihilator maps thus  induce order-reversing maps between the lattices $_R\mathcal{L}(R)$ and $\mathcal{L}_R(R)$. Over QF rings, the annihilator maps are mutually inverse bijections, and hence lattice dualities, since mutually inverse order-reversing maps between lattices are always lattice anti-isomorphisms. In general, they are not lattice dualities: while for any two left ideals $I, K\leq R$ it holds that $(I+K)^\perp=I^\perp \cap K^\perp$, the right annihilator of an intersection of two left ideals contains, but need not equal, the sum of their right annihilators.

Annihilator maps induce closure operators. Given a left (right) ideal $I$ ($K$), its \textit{closure} is its double annihilator, i.e. 
\[\bar{I}:= {}^\perp(I^\perp), \quad \quad \bar{K}:= ({}^\perp K)^\perp.\]
For a two-sided ideal, we always specify whether it is regarded as a left or a right ideal. A left (right) ideal that equals its closure is said to be \textit{closed}. A left (right) ideal is closed if and only if it is a left (right) annihilator of a right (left) ideal. Furthermore, 
\[ \bar{I}^\perp = I^\perp, \quad \quad {}^\perp{\bar{K}}={}^\perp K.\]

A ring $R$ is called a \textit{left (right) minannihilator ring} if all simple left (right) ideals are closed. It is \textit{left (right) mininjective} if every $R$-homomorphism from a simple left (right) ideal to $R$ extends to an endomorphism of ${}_RR$ ($R_R$), i.e. is given by right (left) multiplication by an element of $R$.

A ring is a \textit{dual ring} if all left and right ideals are closed. Some authors prefer the name \textit{annihilator ring} to emphasise that all one-sided ideals are annihilators. We prefer the name dual ring, since a ring has an abstract lattice duality ${}_R\mathcal{L}(R)\cong_{op}\mathcal{L}_R(R)$ if and only if it is a dual ring:
\begin{Thm}\label{ThmHerbAnh}
Let $R$ be a ring with a lattice duality ${}_R\mathcal{L}(R)\cong_{op} \mathcal{L}_R(R)$.

Then the annihilator maps induce a duality between left and right ideals, and the ring $R$ is semiperfect  with essential socles.   

Moreover, such a ring has a Nakayama permutation and the socles coincide.
\end{Thm}
\begin{dukaz}
The first part is [AHM 00, Thm. 2.1], while the \textit{In particular} part follows from [HN 85, Thms. 3.5, 4.2].    
\end{dukaz}
Given a ring $R$ and a positive integer $n$, we can extend the notion of annihilator maps to $R^n$ via the dot product.

\subsection{QF rings}\label{SecQF}

In this section, we survey characterisations of QF rings among Artinian rings. Since Artinian rings are linearly compact and have essential socles, Theorems \ref{ThmMain} and \ref{ThmPF} imply that an Artinian ring is QF if and only if it satisfies any (and hence all) of Conditions \ref{Cnak}–\ref{SI}. In particular, the following theorem is a special case of these results.  Our aim here is to place these conditions in their historical context before generalising them. We list those conditions that have a classical counterpart, numbered as in Theorems \ref{ThmMain} and \ref{ThmPF}

\begin{Thm}
    Let $R$ be an Artinian ring. 

    Then $R$ is QF if and only if any (and hence all) of the following  conditions hold:

\ref{Nak} $R$ has a Nakayama permutation [Nak. 39, Nak. 41a].

 \ref{CAnnFull} The annihilator maps induce a lattice duality
${}_R\mathcal{L}(R) \cong_{op} \mathcal{L}_R(R)$ [Nak. 41a].

\ref{Kasch} $R$ is a Kasch minannihilator ring [Nak. 41a, Thm. 6].

\ref{CDualTopDirect} There are lattice dualities

\[{}_R\mathcal{L}(\toph(R)) \cong_{op} \mathcal{L}_R(S_r)
    \quad \text{and} \quad
  {}_R\mathcal{L}(S_l)  \cong_{op} \mathcal{L}_R(\toph(R))
\quad  \textit{[Nak. 41b, Thm. 1].}\]

    \ref{CDualFull} There is a lattice duality  ${}_R\mathcal{L}(R) \cong_{op} \mathcal{L}_R(R)$ [Nak. 41b, Thm. 2].

\ref{SI} $R$ is self-injective [EN 55, Thm. 18].

\ref{Canncodes} For any positive integer $n$, the annihilator maps induce a duality  ${}_R\mathcal{L}(R^n) \cong_{op} \mathcal{L}_R(R^n)$ [Die. 58, (3.1)].

\ref{CMinj} $R$ is a mininjective ring [NY 97, Cor. 4.8].    
\end{Thm}
\begin{Remark}
    In [Nak. 41a], the concept of a Kasch ring had not yet been developed, and the original theorem does not contain Condition \ref{Kasch} in this formulation. Indead, it   
    contains an equivalent condition that the Jacobson radical is closed as both a left and a right ideal, see Proposition \ref{PropKasch}(i), (ii).
\end{Remark}

\section{Nakayama permutation}\label{SecNak}

As in [NY 03], we consider semiperfect rings a natural setting for defining a Nakayama permutation. The concept is more robust and useful if the socles of a ring are essential or at least coincide (Lemma \ref{LemmaKaschQF}), but rings with a Nakayama permutation whose socles are not essential exist [Kra. 25, Ex. 22].

\begin{Def}\label{DefNak}
    Let $R$ be a semiperfect ring with a basic set of idempotents $e_1,\dots, e_k$ and let $\pi\in \text{Sym}_k$.

        $R$ is a \emph{ring with a Nakayama permutation $\pi$} if the following two conditions hold:
    \begin{align}
    \forall i \leq k \colon \quad & \soc(e_iR) \cong \toph(e_{\pi(i)}R) \tag{R} \\
    \forall i \leq k \colon \quad & \soc(Re_{\pi(i)}) \cong \toph(Re_{i}). \tag{L}
\end{align}   
\end{Def}

In particular, a ring with a Nakayama permutation is a QF-2 ring, where a ring is said to be \textit{left (right) QF-2} if the left (right) ideals generated by primitive idempotents have simple socles. Wood refers to this as \say{\textit{The real content hidden in [the definition]}} [Wood 99, page 557].  It turns out that a semiperfect ring with coinciding socles has a Nakayama permutation if and only if it is QF-2 (Thm. \ref{ThmMain}\ref{CHN}, cf. proof of [HN 85, Thm. 4.2]).

Another immediate corollary of Definition \ref{DefNak} is that every simple left (right) module embeds in $S_l$ ($S_r$). Such rings are said to be \textit{left (right) Kasch}. It is obvious that a semiperfect Kasch QF-2 ring has a permutation as in (R) on both sides, and it turns out that, under mild conditions, these are inverse to each other:

\begin{Lemma}\label{LemmaKaschQF}
    Let $R$ be a semiperfect ring. 

    (i) If $R$ is QF-2 and $S_r=S_l$, then $R$ has a Nakayama permutation.

(ii) If $R$ has a Nakayama permutation and essential left socle, then $S_l=S_r$.

    (iii) If $R$ is a right QF-2 right Kasch ring with an essential left socle, then  $S_r\leq S_l$.
\end{Lemma}
\begin{dukaz}
(i) Let $S:=S_l=S_r$. For $j\leq k$, the left ideal $Se_j=\\soc(Re_j)$ is
simple, since $R$ is left QF-2. By [CR 62, Thm. 54.12], we have
$Se_j\cong\toph(Re_i)$ if and only if $e_iSe_j\neq 0$.  As $e_1,\dots,e_k$ is a
basic set, for each $j\leq k$ there is exactly one $i\leq k$ with
$e_iSe_j\neq 0$. We set $\pi(i):=j$. Dually, since $R$ is right QF-2, each $e_iS=\\soc(e_iR)$ is simple, so for
each $i\leq k$ there is exactly one $j\leq k$ with $e_iSe_j\neq 0$. Thus every row and every column of the
$k\times k$ array $(e_iSe_j)_{i,j}$ contains exactly one nonzero block, so $\pi$
is a permutation. Since $\\soc(e_iR)\cong\toph(e_{\pi(i)}R)$ if and only if
$e_iSe_j\neq 0$ if and only if $\\soc(Re_{\pi(i)})\cong\toph(Re_i)$, $\pi$ is a Nakayama permutation.

(ii) This is shown in the proof of [NY 03, Thm. 3.21].

    (iii) Condition $S_r\subseteq S_l$, being QF-2 Kasch ring and essentiality of a left socle are Morita-invariant properties [NY 03, Lemma 3.19], so we can assume that $R$ is basic. Now $S_r\cong \oplus_{i=1}^k \soc(e_iR)$ where the modules $\soc(e_iR)$ are simple and pairwise non-isomorphic. Thus, each simple right ideal equals its corresponding homogeneous component of $S_r$, so each simple right ideal is a two-sided ideal. 

    Now let $T$ be a simple right ideal. Since it is also a left ideal and $S_l$ is an essential left ideal, $T\cap S_l$ is nonzero. Because $S_l$ is also a right ideal,  $T\cap S_l$ is a right ideal contained in $T$ and hence equal to $T$, showing that  $S_r\leq S_l$. 
\end{dukaz}

 The Nakayama permutation provides additional information about the structure of the ring. 

Cycles in the Nakayama permutation induce an equivalence relation on isomorphism classes of simple left (right) modules such that equivalent simple modules have isomorphic endomorphism rings. The relation is given by pairing  $\toph(Re_i)\sim \toph(Re_{\pi(i)})$ ($\toph(e_iR)\sim \toph(e_{\pi(i)}R)$). 

\begin{Thm}
    Let $R$ be a semiperfect ring with a Nakayama permutation $\pi$ such that $S_l=S_r$ and let $i\leq k$.

    Then there is an isomorphism of  skew fields:
    \[\End_R(\toph(Re_i))\cong  \End_R(\toph(Re_{\pi(i)})).\]
\end{Thm}
\begin{dukaz}
The case of PF rings follows from [Kra. 26a, Prop. 11]. The general case is proved in [Kra. 25, Prop. 18].    
\end{dukaz}

\begin{Prop}\label{PropAnnSimple}
Let $R$ be a semiperfect ring with a Nakayama permutation $\pi$ and coinciding socles, and let $K\subseteq I$ be two right ideals such that  $I/K\cong \toph(e_iR)$ for some $i\leq k$.

Then $^\perp K/^\perp I$ is either zero or a simple left module isomorphic to $\toph(Re_{\pi^{-1}(i)})$.
\end{Prop}
This result is taken from the proof of [Nak. 41a, Thm. 7], specifically the last paragraph of page 9. We omit the proof, as Nakayama's argument remains valid in our more general setting. It can even be extended to submodules of finitely generated free modules [Kra. 26c, Lemma 13], but we do not need the more general result here. The factor $^\perp K/^\perp I$ can indeed be zero, as there are rings with Nakayama permutations and coincicing socles that are not dual rings (Ex. \ref{ExLcnotess}) since dual rings need to have essential socles (Thm. \ref{ThmHerbAnh}).

We now formulate the main result of this section. The proof is in Section \ref{SecProof} after we establish the necessary lemmas  in the following two subsections.

\begin{Thm}\label{ThmMain}
Let $R$ be a semiperfect ring. Then the following are equivalent:

     \begin{enumerate}[label=(\arabic*), ref=(\arabic*), start=1]

\item \label{Cnak} $R$ has a Nakayama permutation and $S_l=S_r$.

\item \label{CHN} $R$ is QF-2 and $S_l=S_r$.

\item \label{Kasch} $R$ is a Kasch minannihilator ring.

\item \label{closed} All semisimple left (right) ideals and all left (right) ideals containing $J$ are closed.    

\item \label{CAnnTop} When we identify $R$-submodules of $\toph(R)$ with one-sided ideals in $R$ containing $J$, the annihilator maps then induce lattice dualities 
\[
    {}_R\mathcal{L}(\toph(R)) \cong_{op} \mathcal{L}_R(S_l)
    \quad \text{and} \quad
  {}_R\mathcal{L}(S_r)  \cong_{op} \mathcal{L}_R(\toph(R)).\]

\end{enumerate}

If, furthermore, $R$ has essential socles, then the above conditions are also equivalent to:

\begin{enumerate}[label=(\arabic*), ref=(\arabic*), resume]

\item \label{CDualTop} ${}_R\mathcal{L}(\toph(R)) \cong {}_R\mathcal{L}(S_l) \quad \text{and} \quad\mathcal{L}_R(\toph(R)) \cong \mathcal{L}_R(S_r)$.
\item \label{CDualTopDirect} $ {}_R\mathcal{L}(\toph(R)) \cong_{op} \mathcal{L}_R(S_r)
    \quad \text{and} \quad
  {}_R\mathcal{L}(S_l)  \cong_{op} \mathcal{L}_R(\toph(R)).$

\item \label{CQF-2} $R$ is a Kasch QF-2 ring.

\item \label{CMinj} $R$ is a mininjective ring.

\item \label{Nak} $R$ has a Nakayama permutation.
\end{enumerate}
\end{Thm}

\subsection{Kasch rings}

We recall classical characterisations of Kasch rings and use them to study Kasch minannihilator rings. 
\begin{Prop}\label{PropKasch}
    Let $R$ be a semiperfect ring.

    Then $J^\perp = S_l$. Moreover, the following are equivalent:

    (i) $R$ is a left Kasch ring.

    (ii) $^\perp S_l=J$, i.e. $J$ is a closed left ideal.

(iii) All proper left ideals have a nonzero right annihilator.

(iv) All maximal left ideals are closed.

(v) All left ideals containing $J$ are closed.

If any (and hence all) of these conditions hold, then $J^\perp$ has a nonzero intersection with all nonzero closed right ideals.
\end{Prop}
\begin{dukaz}
    Since semiperfect rings are semilocal, the first claim holds. The equivalence of (i) and (ii) corresponds to the equivalence of (c) and (d) in [Die. 58, (4.2)]. The proof works the same, even though the original result assumes the ring is Artinian.    The equivalence of (i) and (iv) is [Lam 99, Cor. 8.28].  

    We now prove the equivalence (iii)$\Leftrightarrow$(iv). Let $I$ be a proper left ideal. Then $I$ is contained in some maximal left ideal $M$ and hence $M^\perp \leq I^\perp$. It follows that if all maximal left ideals have nonzero right annihilators, all proper left ideals have nonzero right annihilators. Now $M\leq \bar{M}\leq R$, so $M$ is closed if and only if $\bar{M}$ is not the whole $R$. In a unital ring, this is equivalent to $M^\perp$ being nonzero.
    
   The implication (v)$\implies$(iv) is trivial. For
(iv)$\implies$(v), note that since $R/J$ is semisimple, every left ideal
containing $J$ is an intersection of maximal left ideals, and an intersection
of closed left ideals is closed, as $\bigcap_\alpha {}^\perp X_\alpha
={}^\perp\big(\bigcup_\alpha X_\alpha\big)$.

   The final claim is a modification of [HN 85, Lemma 3.2]. Let $X$ be a nonzero
closed right ideal. Since $X=({}^\perp X)^\perp$, we have
\[J^\perp\cap X=J^\perp\cap({}^\perp X)^\perp=(J+{}^\perp X)^\perp.\]
Suppose that $J^\perp\cap X=0$. Then the left ideal $J+{}^\perp X$ has zero right
annihilator, so $J+{}^\perp X=R$ by (iii). Since $J$ is superfluous as a left
ideal (Nakayama's lemma), it follows that ${}^\perp X=R$, and hence
$X=({}^\perp X)^\perp=R^\perp=0$, a contradiction.
\end{dukaz}

We can now prove the key lemma for the implication \ref{Kasch}$\implies$\ref{Cnak} in Theorem \ref{ThmMain}:
\begin{Lemma}\label{Lemma2->1}
Let $R$ be a semiperfect Kasch minannihilator ring.

Then $S_l=S_r$ and $R$ is a QF-2 ring.  
\end{Lemma}
\begin{dukaz}
We first show that $S_l=S_r$. Since $R$ is a minannihilator ring, all simple right ideals are closed, so they have a nonzero intersection with $J^\perp$ (Prop. \ref{PropKasch}). So all simple right ideals are contained in $J^\perp$, hence $S_r\subseteq J^\perp=S_l$.  Similarly, $S_l\subseteq S_r$.

We now show that the ring is a right QF-2 ring. The proof that $R$ is a left QF-2 ring is analogous. Let $e\in R$ be an idempotent, then 
\[(R(1-e)+J)^\perp= J^\perp\cap (R(1-e))^\perp = S_l\cap eR=S_r\cap eR=\soc(eR).\]

If $e$ is a primitive idempotent, then $R(1-e)+J$ is a maximal left ideal. In a Kasch minannihilator ring, the annihilator maps induce a bijection between maximal left (right) ideals and simple right (left) ideals, so $\soc(eR)$ is a simple right ideal. 
\end{dukaz}

\subsection{Duality between top and socle}

We first prove the implication \ref{CDualTop}$\implies$\ref{CQF-2} in Theorem \ref{ThmMain}. It is a classical observation by Nakayama that in an Artinian ring, the lattice isomorphisms between the socles and the top imply the existence of a Nakayama permutation [Nak. 41b, Thm. 1]. We extend this to the semiperfect setting and provide a more detailed exposition of the lattice-theoretic properties used in the proof.

\begin{Lemma}\label{LemmaBirkhof}
    Let $R$ be a semiperfect ring such that $\soc(Re)\neq 0$ for every primitive idempotent $e\in R$. 

    If ${}_R\mathcal{L}(\toph(R)) \cong {_R}\mathcal{L}(S_l)$, then $R$ is a left Kasch and left QF-2 ring.
\end{Lemma}
\begin{dukaz}
A lattice isomorphism preserves the length of the lattice, hence  $S_l$ and $\toph(_RR)$ have the same composition length. Further, a lattice isomorphism preserves the number of indecomposable components.

 For any module, \textit{atoms} (also called \textit{points} in [Bir. 48]) of its lattice of submodules correspond to simple submodules. A direct sum of any two isomorphic simple modules contains at least three simple submodules. So any two atoms in $_R\mathcal{L}(T^p)$ are \textit{perspective} for any simple left $R$-module $T$ and any positive integer $p$.    Each submodule of a semisimple module is a direct summand, so the lattice of submodules of a semisimple module is \textit{complemented}. Futhermore, as all lattices of submodules of a module, it is  \textit{modular}. It follows that the lattice of submodules of a direct power of a simple module is a \textit{projective geometry} and hence indecomposable [Bir. 48, Cor. to Thm. VIII.6].  
 
 By [Ste. 74, Prop. 1.2], the lattice of submodules of a finitely generated semisimple module decomposes as the product of lattices of its homogeneous components. A homogeneous component is isomorphic to a finite direct power of a simple module, so its lattice is indecomposable by the above argument. Further, this decomposition is unique [Bir. 48, Thm. VI.12]. 

  This shows that $S_l$ and $\toph(_RR)$ have the same number of homogeneous components. Since $\toph({}_RR)$ contains all $k$ isomorphism types of simple left modules, so does $S_l$, i.e. $R$ is left Kasch.

  To prove that $R$ is left QF-2, observe that the composition length of $S_l$ is the sum of the composition lengths of the socles of
$Re_1, \dots, Re_m$. Since each $Re_i$ has a nonzero socle, it contributes at least 1 to the total length. As the sum of these lengths equals $m$, each $\soc(Re_i)$ must have length
exactly 1, i.e. it is simple.
\end{dukaz}

We now prove the key lemma for the implication \ref{Cnak}$\implies$\ref{closed}.

\begin{Lemma}\label{Lemma1->3}
    Let $R$ be a semiperfect ring with a Nakayama permutation and $S_l=S_r$.

    Then all semisimple left ideals are closed.    
\end{Lemma}
\begin{dukaz}
We first prove that the right annihilator map restricted to  $_R\mathcal{L}(S_l)$ is strictly order reversing, i.e. if $I\leq K\leq S_l$ are two left ideals and $K^\perp = I^\perp$, then $I=K$. Since $S_l$ has a finite composition length, it is enough to prove it for $I\leq K$ such that $K/I$ is simple.  We can extend $I\subseteq K$ to a composition series
\[0=I_0\subseteq I_1\subseteq \dots \subseteq I_\lambda=I\subseteq K=I_{\lambda+1}\subseteq \dots \subseteq I_{m}=S_l=S_r,\]
    for some $\lambda< m$, where $m$ is a composition length of $S_l$ since $R$ is left QF-2.

  Because rings with a Nakayama permutation are Kasch, $S_r^\perp=J$ (Prop. \ref{PropKasch}). Applying the right annihilator map gives a series 
\[R=I_0^\perp \supseteq I_1^\perp \supseteq \dots \supseteq S_l^\perp=S_r^\perp=J\]
where consecutive factors are either simple or zero (Prop. \ref{PropAnnSimple}).

Since $R$ has a Nakayama permutation, $\toph(R_R)$ and  $S_l$ have the same composition length $m$, hence none of the consecutive factors is zero, showing that $K^\perp $ is properly contained in $I^\perp$.

We can now prove that $I$ is closed. Since $I\leq S_l=S_r$, we have that $IJ=0$, so $J\leq I^\perp$. Now by Proposition \ref{PropKasch}, we have that $\bar{I}\leq {}^\perp J=S_r$. Since $S_r=S_l$, we see that $\bar{I}$ is a semisimple left ideal. For any left ideal, it holds that $(\bar{I})^\perp=I^\perp$. Since  the right annihilator map restricted to  $_R\mathcal{L}(S_l)$ is strictly order reversing, so $I=\bar{I}$.
\end{dukaz}

\subsection{Proof of Theorem \ref{ThmMain}} \label{SecProof}

\begin{proof}[Proof of Theorem~\ref{ThmMain}]

Trivially \ref{Cnak}$\implies$\ref{Nak}. If $R$ has an essential left socle, then the implication \ref{Nak}$\implies$\ref{Cnak} follows from Lemma \ref{LemmaKaschQF}(ii). 

We now prove the equivalence of the first four conditions.  It is immediate that Condition \ref{closed} implies that $R$ is a minannihilator ring, and it implies that it is Kasch by Proposition \ref{PropKasch}, showing \ref{closed}$\implies$\ref{Kasch}. The implication \ref{Kasch}$\implies$\ref{CHN} is Lemma \ref{Lemma2->1}. Implikation \ref{CHN}$\implies$\ref{Cnak} is Lemma \ref{LemmaKaschQF}(i).  

To prove \ref{Cnak}$\implies$\ref{closed}, Lemma \ref{Lemma1->3} implies that semisimple left (right) ideals are closed, and for those containing $J$ it follows from Proposition \ref{PropKasch}(v) since rings with Nakayama permutation are Kasch.

To see the equivalence of  \ref{closed} with \ref{CAnnTop}, we already established that \ref{closed} implies that $S_l=S_r$. In any semiperfect ring, we have  $J^\perp =S_l$ and $^\perp J=S_r$ (Prop. \ref{PropKasch}), so annihilator maps send left (right) semisimple ideals into right (left) ideals containing the Jacobson radical. Since both families of ideals are closed by  \ref{closed}, the duality from \ref{CAnnTop} follows. Now assuming \ref{CAnnTop},  the lattice of right submodules of $S_l$ complemented because it is anti-isomorphic to the lattice of submodules of the semisimple module $\toph(R)$. It follows that  $S_l$ is semisimple as a right $R$-module and hence $S_l\leq S_r$. Similarly, $S_r\leq S_l$. Since $S_l=S_r$, the implication \ref{CAnnTop}$\implies$\ref{closed} is trivial.

Conditions \ref{CDualTop} and \ref{CDualTopDirect} are equivalent in any semilocal ring. The correspondence theorem gives natural isomorphisms \[_{\toph(R)}\mathcal{L}(\toph(R))\cong {}_{R}\mathcal{L}(\toph(R))\quad \text{and} \quad \mathcal{L}_{\toph(R)}(\toph(R))\cong \mathcal{L}_R(\toph(R)).\]
Because $\toph(R)$ is a semisimple ring and hence a dual ring, we have \[{}_R\mathcal{L}(\toph(R)) \cong_{op} \mathcal{L}_R(\toph(R)),\]
so it follows that \ref{CDualTop} is equivalent to \ref{CDualTopDirect}. For each
$j\leq k$ there is exactly one $i\leq k$ with $e_iSe_j\neq 0$.
    
  For the rest of this proof, we assume that $R$ has essential socles and prove the equivalence of the remaining conditions.  
  As discussed below Definition \ref{DefNak}, any ring with a Nakayama permutation is Kasch and QF-2, so \ref{Nak} implies \ref{CQF-2}. The implication \ref{CQF-2}$\implies$\ref{Nak}  follows from Lemma \ref{LemmaKaschQF}, parts (iii) and (i).    

    Since socles are essential,  all  nonzero one-sided ideals have nonzero socles, so in particular  the ideals $Re_i$ and $e_iR$ do.   
    The implication \ref{CDualTop}$\implies$\ref{CQF-2} then follows from Lemma \ref{LemmaBirkhof}. A mininjective semiperfect ring whose left and right ideals generated by primitive idempotents have nonzero socles is called \textit{minfull} and by [NY 97, Cor. 3.10] such a ring is a Kasch minannhilator ring, showing that \ref{CMinj} implies \ref{Kasch}. A ring is mininjective if and only if it is a minannihilator ring and  $S_l=S_r$ [NY 97, Cor. 2.6], and since we already established that \ref{Kasch} implies \ref{Cnak}, we see that \ref{Kasch} implies \ref{CMinj}.
    
    Finally, to prove that \ref{Nak} implies \ref{CDualTopDirect}, recall that \ref{Nak} implies \ref{Cnak} and \ref{CAnnTop}. In particular, a ring with essential socles and Nakayama permutation has coinciding socles, so the lattice duality from \ref{CAnnTop}  is the same as the one from Condition \ref{CDualTopDirect}.
\end{proof}

\section{Pseudo-Frobenius rings}\label{SecPF}

Classically, a ring $R$ is said to be a left (right) PF ring if ${}_RR$ ($R_R$) is an injective cogenerator, and left PF rings that are not right PF rings are known to exist. It is classical that PF rings are precisely the selfinjective rings with essential socles and Nakayama permutation.  Our main result (Thms. \ref{ThmPF}, \ref{ThmLinear}) is based on the following:

\begin{Prop}\label{PropXue}Let $R$ be a semiperfect ring with essential socles and a Nakayama permutation. 

Then $R$ is PF if and only if any (and hence all) of the following equivalent conditions hold

(i) $R$ is linearly compact.

(ii) $R_R$ is linearly compact and injective.

(iii) $_RR$ is linearly compact and injective.

(iv) $R$ is injective.
\end{Prop}
\begin{dukaz} It is standard that PF rings are self-injective and linearly compact. It follows from W. Xue's work on i-pairs [Xue 97, Cor. 9]  that if any of Conditions (i), (ii) and (iii) holds, then $R$ is PF.  T. Kato showed that a Kasch self-injective ring is PF [Kato 67, Thm. 7] and since any ring with a Nakayama permutation is Kasch, such a ring is necessarily PF.     
\end{dukaz}

As a consequence, we get the following:
\begin{Thm}\label{ThmLinear}
    Let $R$ be and $n>1$ an integer such that 
    \[{}_R\mathcal{L}(R^n)\cong_{op} \mathcal{L}_R(R^n).\]

    Then $R$ is PF.
\end{Thm}
\begin{dukaz}
Let $T:=M_n(R)$. A left (right) submodule $U$ of $R^n$ corresponds to the left (right) ideal of $T$ consisting of all matrices whose rows (columns) lie in $U$, so there is a lattice duality
${}_T\mathcal{L}(T)\cong_{op}\mathcal{L}_T(T)$. By Theorem \ref{ThmHerbAnh},
$T$ is semiperfect with a Nakayama permutation and essential socles. These
properties are Morita invariant, so $R$ has them as well.

By Proposition \ref{PropXue}, it remains to show that $R$ is linearly compact:

Recall that a module $X$ satisfies \textit{AB5*} if
$Y+\bigcap_i X_i=\bigcap_i (Y+X_i)$ for every submodule $Y\leq X$ and every
downwards directed family $(X_i)_i$ of submodules of $X$. By
[BW 97, Lemma 2.2], every module whose lattice of submodules is
anti-isomorphic to the lattice of submodules of some module satisfies AB5*.
Hence $R^n$ satisfies AB5* both as a left and as a right $R$-module. Since
AB5* passes to submodules and $n>1$, the same holds for $R^2$. By symmetry,
it suffices to show that ${}_RR$ is linearly compact.

Let $(a_i+I_i)_i$ be a family of cosets of left ideals of $R$ such that any
finitely many of them have a common element. Adding all finite intersections
to the family, we may assume that the left ideals $I_i$ are directed downwards
and that $a_j-a_i\in I_i$ whenever $I_j\subseteq I_i$.

Consider the left submodules $A_i:=R(1,a_i)+(0\oplus I_i)$ of $R^2$. If
$I_j\subseteq I_i$, then $A_j\subseteq A_i$, so the family $(A_i)_i$ is
directed downwards. Clearly $(0\oplus R)+A_i=R^2$ for every $i$, so AB5*
yields $(0\oplus R)+\bigcap_i A_i=R^2$. Thus there is $s\in R$ such that
$(1,s)\in A_i$ for every $i$. This means that $s\in a_i+I_i$ for every $i$,
so ${}_RR$ is linearly compact.
\end{dukaz}

The essentiality of the socle in Xue's characterisation is indeed needed:
\begin{Ex}\label{ExLcnotess}
Let $p\in \N$ be a prime and $\Z_p$ the ring of $p$-adic integers. 

Then $R:=\Z_p[x]/(px, x^2)$ is a commutative local ring with maximal ideal $\mathfrak{m} = (p, \bar{x}) = (p, x)/(px, x^2)$  and a simple socle generated by $\bar{x}$, so it has a Nakayama permutation.

Since $R$ is a commutative, Noetherian, complete, local
ring, it has a Morita duality [Mat. 58, Thm. 4.2], so it is linearly compact. 

On the other hand, the ring is not Artinian, as witnessed by $pR\supsetneq p^2R \supsetneq p^3R\supsetneq \cdots $, so it cannot be self-injective because self-injective Noetherian rings are Artinian [EN 55, Thm. 18], hence the ring is not PF. 
\end{Ex}

\subsection{Linear compactness and Morita duality as structural properties}\label{Seclc}

Let $R$ be a semiperfect ring with a complete set of pairwise orthogonal local idempotents $e_1, \dots, e_m$ and, for $i\leq m$, let $R_i:=e_iRe_i$. For any $i, j \leq m$, the multiplication in $R$ induces on the abelian group $e_iRe_j$ the structure of an $(R_i\text- R_j)$-bimodule.  In the opposite direction, we may build up a new semiperfect ring from a family of local rings and bimodules over them (Ex. \ref{ExPFstruct}). We refer to such rings as \textit{formal matrix rings}. 

We say that a property of semiperfect rings is \textit{structural} if it can be deduced only from properties of bimodules $e_iRe_j$ regardless of the way multiplication is defined. 

The monograph [KT 17] is a general reference on formal matrix rings, while the article  [Kra. 25] studies in detail the case when the ring has a Nakayama permutation. The construction of rings Morita equivalent to a basic ring is described in [Kra. 26b, Secs. 2.5, 2.6].

\begin{Def}
    Let $R$ and $S$ be two semiperfect rings and $_RU_S$ an $(R\text-S)$-bimodule. 
    
    We say that $(R, U, S)$ is a \emph{Morita duality} if $_RR$ and $S_S$ are linearly compact and the $U$-dual functors
$\Hom_R(-, U)$ and $\Hom_S(-, U)$ induce a contravariant equivalence between
the categories of linearly compact left $R$-modules and linearly compact
right $S$-modules.
\end{Def}

 B. L. Osofsky, in her article laying the foundation for the study of pseudo-Frobenius rings, proved that linearly compact rings are semiperfect [Oso 66, Thm. 2].
 
Over a perfect ring, a module is linearly compact if and only if it has finite length. In particular, a linearly compact perfect ring is Artinian. Over finite rings,  finite and linearly compact modules coincide. See [Xue 92, Chap. 1.3] for the definition and more on linear compactness and Morita duality.

Both the linear compactness of a ring and the existence of a Morita duality are structural properties.

\begin{Thm}\label{ThmStruct}
      (i) $R$ is right linearly compact if and only if  $e_iRe_j$ is a linearly compact right $R_j$-module for any $i, j\leq m$.
    
    (ii) $R$ has a left Morita duality if and only if for any $i, j\leq m$, the ring $R_i$ has a left Morita dual $S_i$ given by an $(R_i\text-S_i)$-bimodule $U_i$, and  $e_iRe_j$ is a linearly compact left $R_i$-module and $\Hom_{R_i}(e_iRe_j, U_i)$ is a linearly compact left $R_j$-module.

    Furthermore, let $E_i$ be the injective envelope of the simple left $R$-module $Re_i/Je_i$.  Then, if $R$ has a left Morita duality, it has a dual isomorphic to a formal matrix ring with $\Hom_R(E_i, E_j)$ in the $(i, j)$-th coordinate, and the multiplication of bimodules  $\Hom_R(E_i, E_j)$ and  $\Hom_R(E_j, E_k)$ is induced by the composition of homomorphisms. 
\end{Thm}
\begin{dukaz}
     Part (i) is due to [Xue 92, Prop. 3.3 \& Lemma 4.9] and part (ii) is due to [Xue 92, Thm. 4.12].
\end{dukaz}
Being right Artinian has a characterisation analogous to Condition (i) [KT 17, Thm. 2.5.1]. A ring is right perfect (semiprimary) if and only if the local corners are right perfect (semiprimary) [Row. 88, Props. 2.7.35, 2.7.14(iii)].

While the existence of a duality follows directly from the Peirce decomposition, whether the ring is PF is not determined by its Peirce decomposition. Müller gave a description of PF rings utilising that given a PF ring $R$ with a Nakayama permutation  $\pi$, the triple $(R_i, e_iRe_{\pi(i)}, R_{\pi(i)})$ is a Morita duality [Mül. 74].

In our previous work, we provided a combinatorial criterion to check whether a ring has a Nakayama permutation and essential socles:

\begin{Thm}[Kra. 25, Thm. 13] \label{ThmCombEss} Let $R$ be a semiperfect basic ring and $\pi\in \text{Sym}_k$.

Then $R$ is a ring with a Nakayama permutation $\pi$ and essential socles if and only if for each $i\leq k$:

(a) The right $R_{\pi(i)}$-module $e_iRe_{\pi(i)}$ has an essential simple socle.

(b) There exists a nonzero $b\in e_iRe_{\pi(i)}$ such that $be_{\pi(i)}Re_j=0$ for all $j\neq \pi(i)$.

(c) For all $j\neq \pi(i)$ and nonzero $c\in e_iRe_j$, it holds that $ce_jRe_{\pi(i)}\neq 0$.

(a') The left $R_i$-module $e_iRe_{\pi(i)}$ has an essential simple socle.

(b') There exists a nonzero $b\in e_iRe_{\pi(i)}$ such that $e_hRe_ib=0$ for all $h\neq i$.

(c') For all $j\neq \pi(i)$ and all nonzero $c\in e_iRe_j$, it holds that $e_{\pi^{-1}(j)}Re_ic\neq 0$.    
\end{Thm}
Because a PF ring has a Nakayama permutation, the following example shows that whether a ring is PF is not a structural property.
\begin{Ex}\label{ExPFstruct}
    Let $S$ be a local commutative PF ring and let $K:=\toph(S)$ have an $S$-action induced by the standard projection $S\twoheadrightarrow S/J(S)$. And consider the set of matrices of the form 
    \[M:=\begin{pmatrix}
        S & S  & K \\
        K & S & S \\
        S& K& S
    \end{pmatrix}\]
 with entrywise addition, where the diagonal copies of $S$ act on the
    off-diagonal entries by multiplication.

    (a) If every product of two off-diagonal entries is zero, then $M$ is a
    ring with a Morita duality (Thm. \ref{ThmStruct}(ii)). It has no Nakayama
    permutation, since $\soc(e_1M)$ contains the non-isomorphic simple modules
    $(0, \soc(S), 0)$ and $(0,0,K)$. Hence $M$ is not PF.

    (b) Fix an isomorphism $\iota\colon K\to \soc(S)$ and redefine the three
    products $K\times K\to S$, at positions $(1,3)(3,2)$, $(2,1)(1,3)$ and
    $(3,2)(2,1)$, as $(a,b)\mapsto \iota(ab)$. All other products are as in (a). The Peirce decomposition is
    unchanged, but now $M$ is a PF ring with Nakayama permutation $(1\,2\,3)$. 
\end{Ex}

\subsection{When are linearly compact rings PF?}\label{SecWhen}

We now formulate and prove the second part of our main theorem:
\begin{Thm}\label{ThmPF}
Let $R$ be a linearly compact ring. 

Then $R$ has a Nakayama permutation and essential socles (and hence satisfies all of Conditions \ref{Cnak}-\ref{Nak}) if and only if any (and hence all) of the following equivalent conditions holds

\begin{enumerate}[label=(\arabic*), ref=(\arabic*), start=11]

\item \label{CPF} $R$ is PF.

\item \label{Canncodes} For any positive integer $n$, the annihilator maps induce a lattice duality  ${}_R\mathcal{L}(R^n) \cong_{op} \mathcal{L}_R(R^n)$.

\item \label{CAnnsinglen} There exists an integer $n>1$ such that there is a lattice duality  ${}_R\mathcal{L}(R^n) \cong_{op} \mathcal{L}_R(R^n)$.

\item \label{CAnnFull} The annihilator maps induce a lattice duality
${}_R\mathcal{L}(R) \cong_{op} \mathcal{L}_R(R)$.

\item \label{CDualFull} There is a lattice duality  ${}_R\mathcal{L}(R) \cong_{op} \mathcal{L}_R(R)$

\item \label{SI} $R$ is selfinjective and has essential socles.

\end{enumerate}
\end{Thm}
By [HN 85, Ex.  6.1], a dual ring need not be self-injective, so the assumption of linear compactness is really needed for the implication \ref{CAnnFull}$\implies$\ref{CPF}.
\begin{dukaz}

Implication \ref{CPF}$\implies$\ref{Canncodes} is  is a classical result  [Lam 99, Prop. 19.46] and \ref{Canncodes} trivially implies  \ref{CAnnsinglen}. Even without the assumption of linear compactness,  \ref{CAnnsinglen} implies \ref{CPF} (Thm. \ref{ThmLinear}).

In any ring, we have \ref{Canncodes}$\implies$\ref{CAnnFull}$\implies$\ref{CDualFull}. By Theorem \ref{ThmHerbAnh},  such a ring is necessarily semiperfect with a Nakayama permutation and essential socles. Since $R$ is assumed to be linearly compact, it is PF by Proposition \ref{PropXue}.

 It is classical that a PF ring $R$  is self-injective with essential socles. Now a self-injective ring is necessarily a mininjective ring, and linearly compact ring is semiperfect, so by Theorem \ref{ThmMain}\ref{CMinj} Condition \ref{SI} implies that  $R$ has a Nakayama permutation.
\end{dukaz}

\bigskip

\textbf{Bibliography}

[AHM 00] P. N. Ánh, D. Herbera, C. Menini. (2000). Baer and Morita Duality. \textit{J. Alg.} 232(2).  462-484. https://doi.org/10.1006/jabr.2000.8377

[Bir. 48] G. Birkhoff. (1948). Lattice Theory, Revised Edition. (American Mathematical Society). ISBN: 0821889532.

    [BW 97] G. M. Brodskii, R.  Wisbauer. (1997) On duality theory and AB5* modules. \textit{J. Pure Appl. Algebra.} 121(1). 17-27. https://doi.org/10.1016/S0022-4049(96)00041-2

[CR 62] C. W. Curtis, I. Reiner. (1962). Representation Theory of Finite Groups and Associative Algebras. (Interscience). 

[Die. 58] J. Dieudonné. (1958). Remarks on quasi-Frobenius rings. Ill. J. Math. 2(3). 346-354. https://doi.org/10.1215/ijm/1255454538

[Dou. 26]  S. T. Dougherty. (2026). A characterization of finite commutative Frobenius rings and applications to algebraic coding theory. Adv. Math. Commun. 20. 113-117. https://doi.org/10.3934/amc.2025032

[EN 55] S. Eilenberg, T. Nakayama. (1955). On the Dimension of Modules and Algebras, II: (Frobenius Algebras and Quasi-Frobenius Rings). \textit{Nagoya Math. J.} 9. 1-16. https://doi.org/10.1017/S0027763000023229

[Ful. 69] K. Fuller. (1969). On indecomposable Injectives over Artinian Rings. \textit{Pac. J. Math.} 29(1). 115-135 https://doi.org/10.2140/pjm.1969.29.115

[HN 85] C. R. Hajarnavis, N. C. Norton. (1985). On Dual Rings and their Modules. \textit{J. Alg.} 93(2). 253-266. https://doi.org/10.1016/0021-8693(85)90159-0

[Kato 67] T. Kato. (1967). Self-injective rings.\textit{Tohoku Math. J.} 19(4). 485-495.
https://doi.org/10.2748/tmj/1178243253

[Kra. 25] D. Krasula. (2025). Formal matrix representations of rings with a Nakayama permutation.  https://arxiv.org/pdf/2504.14285

[Kra. 26a] D. Krasula. (2026). Endomorphism rings of Simple Modules and Block Decomposition. \textit{J.
Algebra Its Appl.} 25(12). https://doi.org/10.1142/S0219498826501562

[Kra. 26b]  D. Krasula. (2026). Semiperfect rings with a Nakayama permutation: A survey of Double
annihilator property and Size condition. https://arxiv.org/abs/2512.22074

[Kra. 26c]  D. Krasula. (2026). Free and projective LCD codes. https://arxiv.org/pdf/2609.15423

[KT 17] P. Krylov, A. Tuganbaev. (2017). Formal Matrices. Algebra and Applications 23. (Springer).
https://doi.org/10.1007/978-3-319-53907-2

[Lam 99] T. Y. Lam. (1999). Lectures on Modules and Rings. Graduate Texts in Mathematics 189. (Springer). https://doi.org/10.1007/978-1-4612-0525-8

[Mat. 58] E. Matlis. (1958). Injective Modules over Noetherian Rings. \textit{Pac. J. Math.} 8(3). 511-528. https://doi.org/10.2140/pjm.1958.8.511

[Mül. 70] B. J. Müller. (1970). On Semi-perfect Rings. \textit{Illinois J. Math.} 14(3). 464-467. https://doi.org/10.1215/ijm/1256053082

[Mül. 74] B. J. Müller. (1974). The Structure of Quasi-Frobenius Rings.\textit{ Can. J. Math.} 26(5).
1141-1151. https://doi.org/10.4153/CJM-1974-106-7

[Nak. 39] T. Nakayama. (1939). On Frobeniusean Algebras. I. \textit{Ann. Math.} 40(3). 611-633.
https://doi.org/10.2307/1968946

[Nak. 41a] T. Nakayama. (1941). On Frobeniusean Algebras II. \textit{Ann. Math.} 42(1). 1-21.
https://doi.org/10.2307/1968984

[Nak. 41b] T. Nakayama. (1941). Algebras with anti-isomorphic left and right ideal lattices. \textit{Proc.
Imp. Acad.} 17(3). 53-56 https://doi.org/10.3792/pia/1195578880

[NY 97] W. Nicholson, M. Yousif. (1997). Mininjective Rings. \textit{J. Alg.} 187(2). 548-578.\\ https://doi.org/10.1006/jabr.1996.6796

[NY 03] W. Nicholson, M. Yousif. (2003). Quasi-Frobenius Rings. 
Cambridge Tracts in Mathematics 158. (Cambridge University Press).
https://doi.org/10.1017/CBO9780511546525

[Oso 66] B.L. Osofsky. (1966). A generalization of quasi-frobenius rings. \textit{J. Alg.} 4(3). 373-387.  
https://doi.org/10.1016/0021-8693(66)90028-7

[Row. 88] L. Rowen. (1988). Ring Theory I. Pure and Applied Mathematics 127. (Elsevier).

[Ste. 74] Stephenson, W. (1974). Modules Whose Lattice of Submodules is Distributive. \textit{Proc. Lond. Math. Soc.}  (3)
28. 291–310.  https://doi.org/10.1112/plms/s3-28.2.291

[Wood 99] Wood, J. A. (1999). Duality for Modules over Finite Rings and Applications to Coding Theory. \textit{Am. J. Math.} 121(3).  555–575. http://www.jstor.org/stable/25098937

[Xue 92] W. Xue. (1992). Rings with Morita Duality. Lecture Notes in Mathematics 1523. (Springer). https://doi.org/10.1007/BFb0089071

[Xue 97]  W. Xue. (1997). On a Theorem of Fuller. \textit{J. Pure Appl. Algebra}. 122(1-2). 159-168. https://doi.org/10.1016/S0022-4049(96)00070-9

\end{document}